\documentclass[11pt]{amsart}
\usepackage{amsmath,amssymb,amsthm}
\usepackage[margin=1.15in]{geometry}
\usepackage[colorlinks=true,linkcolor=blue,citecolor=blue,urlcolor=blue]{hyperref}

\newtheorem{theorem}{Theorem}[section]
\newtheorem{lemma}[theorem]{Lemma}
\newtheorem{proposition}[theorem]{Proposition}
\newtheorem{question}[theorem]{Question}
\newtheorem{corollary}[theorem]{Corollary}
\theoremstyle{definition}
\newtheorem{definition}[theorem]{Definition}
\newtheorem{example}[theorem]{Example}

\newcommand{\FF}{\mathcal F}
\newcommand{\TT}{\mathcal T}
\newcommand{\UU}{\mathcal U}
\newcommand{\VV}{\mathcal V}

\newcommand{\NN}{\mathbb N}
\newcommand{\ZZ}{\mathbb Z}
\newcommand{\RR}{\mathbb R}
\newcommand{\mdim}{\operatorname{mdim}}
\newcommand{\Widim}{\operatorname{Widim}}
\newcommand{\ord}{\operatorname{ord}}

\newcommand{\Fol}{F{\o}lner}
\newcommand{\fd}{f_{\downarrow}}

\title[Finite thickening of Ornstein--Weiss limits]{Finite thickening of Ornstein--Weiss limits and relative mean dimension}
\author{Yaohui Qu}
\address{\hskip-\parindent
Y.Q., School of Mathematical Sciences, Fudan University, Shanghai 200433, China.}
\email{24110180022@m.fudan.edu.cn}

\author{Bingbing Liang}
\address{\hskip-\parindent
B.L., School of Mathematical Sciences, Soochow University,
Suzhou 215006, China.}
\email{bbliang@suda.edu.cn}

\author{Guohua Zhang}
\address{\hskip-\parindent
G.Z., School of Mathematical Sciences, Fudan University, Shanghai 200433, China.}
\email{chiaths.zhang@gmail.com}

\date{}

\begin{document}

\begin{abstract}
Let $G$ be a countable discrete amenable group and let $f$ be a
right-invariant and subadditive function on finite subsets of $G$. We prove that the Ornstein--Weiss limit of $f$ equals
\[
\sup_{K\ni e}\inf_{\varnothing\ne F\Subset G}
                  \frac{f(KF)}{|F|},
\]
where $K$ ranges over finite subsets of $G$. The proof uses the quasi-tiling machinery and a monotone lower
envelope function
$f_{\downarrow}(A)=\inf_{B\supseteq A}f(B)$.
Consequently, many dynamical invariants such as entropy and mean dimension coincide with their naive versions.

As a further application, we prove that relative mean dimension equals the supremum of the lower mean dimensions of the fibers along every fixed tempered \Fol\ sequence. A counterexample is constructed to show that the tempered condition is indispensable even for $\ZZ$-actions.
\end{abstract}

\maketitle

\section{Introduction}

The Ornstein--Weiss lemma associates an asymptotic density to an
invariant subadditive function on the finite subsets of an amenable
group. It is fundamental to guarantee the nice properties of numerous dynamical invariants including entropy and mean dimension for actions of amenable groups \cite{OW87, LW00}. The existence of a F\o lner
limit, however, does not imply that the limit is the infimum of all
finite-set densities.

On the other hand, replacing a F\o lner limit by an infimum over all nonempty finite sets leads to naive dynamical invariants for actions of any countable groups \cite{B16, DFR16, B17, LY26}. Using the variational principle, Downarowicz, Frej, and Romagnoli proved that topological entropy coincides with naive topological entropy within the framework of amenable group actions \cite{DFR16}. Using some indirect methods, Liang and Yan proved that mean (topological) dimension coincides with its naive version for full shifts and algebraic actions. It remains the following question:
\begin{question}
    For any continuous action of amenable groups, does the mean dimension coincide with its naive version in general?
\end{question}

Motivated by this question, we establish a thickening formula to characterize the Ornstein--Weiss limit in terms of infima over a finite enlargement of the observation set.

Throughout, $\mathcal{F}(G)$ denotes the collection of nonempty finite subsets of a group $G$. The notation $F\Subset G$ means that $F$ is finite, and $e$ denotes the identity. A sequence $(F_n)$ of nonempty finite subsets of $G$ is called a \emph{F\o lner sequence} if
$|gF_n \triangle F_n|/|F_n|\to 0$
for any $g \in G$.

\begin{theorem}[Finite thickening]\label{thm:main}
Let $G$ be a countable discrete amenable group and let $f \colon \FF(G) \to \RR$ be any right-invariant and subadditive function. Then
\[
 c_f:=\lim_{n\to\infty}\frac{f(F_n)}{|F_n|}=\sup_{\substack{K\in\mathcal{F}(G)\\ e\in K}}
           \inf_{F\in\FF(G)}\frac{f(KF)}{|F|}
\]
for every left F\o lner sequence $(F_n)$.
\end{theorem}

The point of this equality is the uniform infimum formula, rather than the existence of the \emph{Ornstein--Weiss limit} $c_f$ for $f$.
We remark that Carrasco-Vargas \cite{CV26} recently obtained a comparable result via the strong exact tiling theorem of Downarowicz, Huczek, and Zhang\cite{DHZ19}. Our approach differs in two respects: it uses only a weaker classical quasi-tiling lemma, and it removes the redundant monotonicity assumption on $f$ by proving that the monotone lower envelope 
\[
 f_\downarrow(A)=\inf_{B\supseteq A,\ B\in\FF(G)}f(B),
\]
has the same \Fol\ limit as $f$ (see Lemma \ref{lem:preserve}).

The first application of this thickening formula is to give a common argument for the coincidence problem between popular dynamical invariants and their naive versions. It turns out that this problem is a much more group-theoretic problem which has little to do with the underlying phase spaces. Recall that a \emph{$G$-system} $G \curvearrowright X$ is a continuous action of $G$ on a compact metrizable space $X$.

\begin{corollary}\label{cor:naive-intro}
For any $G$-system $G \curvearrowright X$ of a countable discrete amenable group, the topological entropy and mean topological dimension coincide with their respective naive versions.
\end{corollary}

\begin{proof}
    We show the case of mean dimension; the topological entropy case follows the same argument. For any finite open cover $\UU$ of $X$ write $D(\UU)$ for the minimal overlapping number $\operatorname{ord}(\VV)$ over all finite open covers $\VV$ refining $\UU$ (see the definitions in Section 2.3). Since $f(F):=D(\UU^F)$ is right-invariant and subadditive, by Theorem \ref{thm:main} we have
    \[
    c_f=\sup_{\substack{K\in\mathcal{F}(G)\\ e\in K}}
           \inf_{F\in\FF(G)}\frac{f(KF)}{|F|} =\sup_{\substack{K\in\mathcal{F}(G)\\ e\in K}} \mdim^{\rm nv}(\UU^K) \leq \mdim^{\rm nv}(X).
    \]
    Here $\mdim^{\rm nv}(\UU)$ is defined as $\inf_{F\in\FF(G)}\frac{D(\UU^F)}{|F|}$ and $\mdim^{\rm nv}(X):=\sup_{\UU} \mdim^{\rm nv}(\UU)$ is the \emph{naive mean dimension} of $G \curvearrowright X$.
    It follows that $\mdim(X) \leq \mdim^{\rm nv}(X)$.
    The reverse inequality is trivial by definition.
\end{proof}

Our second application concerns the order of taking a supremum over fibers and a \Fol\ limit.
The notion of relative mean dimension was originally introduced by Tsukamoto for $\ZZ$-actions in \cite{T25} when he considered a dynamical analogue of the classical Hurewicz dimension-lowering inequality. It has recently been investigated in \cite{L26,LQ25,HOST}. For a factor map $\pi \colon X \to Y$ between two $G$-systems and a F\o lner sequence $\FF=(F_n)$ of $G$, denote by $\mdim(\pi)$ the relative mean dimension of $\pi$, and by $\underline{\mdim}(K, \FF)$ (similarly $\overline{\mdim}(K, \FF)$) the lower (upper) mean dimension of a closed subset $K$ of $X$ (see the definitions in Section 2.3). The following theorem extends \cite[Proposition 1]{T25} from $\ZZ$-actions to actions of amenable groups.

\begin{theorem}[Fiber formula]\label{thm:fibers-intro}
If a F\o lner sequence $\mathcal F=(F_n)$ is tempered, then
\[
 \mdim(\pi)=\sup_{y\in Y}\underline{\mdim}(\pi^{-1}(y),\FF)
           =\sup_{y\in Y}\overline{\mdim}(\pi^{-1}(y),\FF).
\]
\end{theorem}

For $G=\ZZ$ and the intervals $F_n=\{0,\ldots,n-1\}$, the above equality is Tsukamoto's fiber formula \cite[Proposition 1.1]{T25}.
Theorem~\ref{thm:fibers-intro} extends it to tempered sequences in countable amenable groups.
Its proof uses a finite thickening which is a variant of the finite-completion lemma \ref{lem:completion}. This approach can control the complement of a selected family of low-width tiles. In addition, in Lemma \ref{lem:covering}, temperedness supplies a weak version of Lindenstrauss' machinery on a variant of Vitali's covering for amenable groups \cite{Lin01}.

Since every F{\o}lner sequence admits a tempered F{\o}lner subsequence \cite[Proposition 1.4]{Lin01}, Theorem \ref{thm:fibers-intro} implies the following.

\begin{corollary}\label{upper equality}
For any F{\o}lner sequence $\FF$ of $G$ and any factor map $\pi \colon X \to Y$, we have
\[
\mdim(\pi) =\sup_{y \in Y} \overline{\mdim}(\pi^{-1}(y), \FF).
\]
In particular, the right-hand side is independent of the choice of $\FF$.
\end{corollary}

\begin{proof}
    Let $\FF'$ be a tempered subsequence of $\FF$. By Theorem \ref{thm:fibers-intro}, we obtain
    \[
    \mdim(\pi) =\sup_{y\in Y}\overline{\mdim}(\pi^{-1}(y),\FF') \leq \sup_{y\in Y}\overline{\mdim}(\pi^{-1}(y),\FF) \leq \mdim(\pi).
    \]
\end{proof}

In Section 5, a counterexample is constructed to show that a non-tempered sequence and a factor map can satisfy
\[
 \mdim(\pi)=p>q=\underline{\mdim}(\pi^{-1}(y), \FF)
 \quad\text{for every }y\in Y.
\]
Thus the lower-fiber assertion cannot be extended to all \Fol\ sequences.

\noindent{\it Acknowledgements.}
 The second author is supported by NSFC grant 12271387. 

\medskip
\noindent\textbf{AI Statement.} 
Theorem \ref{thm:fibers-intro} was originally proved in 2023, relying on Lindenstrauss's machinery for amenable groups. With the help of the ChatGPT 6.0 Astra model, we first obtained Theorem \ref{thm:main} and then used it to produce a more elementary proof of Theorem \ref{thm:fibers-intro}. The paper is organized mainly by the authors, who take full responsibility for its correctness.
\section{Preliminaries}

Throughout the paper $G$ denotes a countable discrete group.
Write $KF=\{kf:k\in K,\ f\in F\}$ for any subsets $K, F \subseteq G$.

\subsection{Amenable groups and the Ornstein--Weiss lemma}
The group $G$ is called \emph{amenable} if for every $K\in \FF(G)$ and every $\delta>0$ there exists an $F\in \FF(G)$ with $|KF\setminus F|<\delta |F|$. Such an $F$ is called \emph{$(K, \delta)$-invariant}.

The following is a classical quasi-tiling result on amenable groups \cite[Section I.2, Theorem 6]{OW87}\cite[Theorem 8.3]{L12}.

\begin{lemma}[Quasi-tiling]\label{lem:OW}
Let $G$ be a countable discrete amenable group, $0 < \varepsilon, \delta <1$ and $L \in \FF(G)$. Then there exist $S_1,\dots, S_q \in \FF(G)$, $\delta' > 0$, and $K \in \FF(G)$ satisfying:
\begin{enumerate}
    \item[(i)] each $S_j$ is $(L,\delta)$-invariant;
    \item[(ii)] for every $(K, \delta')$-invariant $F \in \FF(G)$, there exist $C_1, \cdots, C_q \in \FF(G)$ such that
    \[
    \bigsqcup_{j=1}^q \bigsqcup_{c \in C_j} S_jc \subseteq F
    \]
    is a pairwise disjoint union and $\left|F\setminus\bigsqcup_{j=1}^q S_jC_j\right|<\varepsilon|F|$.
\end{enumerate}
\end{lemma}

We call such $S_j$ the \emph{shapes}, $C_j$ the \emph{tiling centers}, and $\mathcal{T}=\{S_jc: j=1, \cdots, q,\ c \in C_j\}$ a \emph{quasi-tiling for $F$ up to coverage error $\varepsilon$}.

For an $\RR$-valued function $m$ defined on $\FF(G)$, we say that $m(F)$ \emph{converges to $c\in \RR$ when $F\in \FF(G)$ becomes more and more left invariant}, denoted by
\[
\lim_F m(F)=c,
\]
if for any $\varepsilon>0$ there are some $K \in \FF(G)$ and $\delta > 0$ such that $|m(F)-c|<\varepsilon$ for all $(K, \delta)$-invariant $F \in \FF(G)$.

\begin{definition}
    Let $f \colon \FF(G) \to \RR$ be a function. We say
\begin{enumerate}
    \item $f$ is \emph{right-invariant} if $f(Fs)=f(F)$ for all $F \in \FF(G)$ and $s \in G$;
    \item $f$ is \emph{subadditive} if $f(F_1\cup F_2) \leq f(F_1) + f(F_2)$ for all $F_1, F_2 \in \FF(G)$;
    \item $f$ is \emph{monotone} if $f(F_1)\leq f(F_2)$ for all $F_1 \subseteq F_2 \in \FF(G)$.
\end{enumerate}
\end{definition}

Note that the subadditivity of $f$ implies nonnegativity on nonempty finite sets. The following strong version of the Ornstein--Weiss lemma is mainly due to Gromov \cite[1.3.1]{G99m}. See also \cite[Theorem 4.38, Theorem 4.48]{KLb} and \cite[Theorem 9.4.1]{C15}.

\begin{lemma}\label{OW}
Let $f \colon \FF(G) \to \RR$ be a right-invariant and subadditive function.
Then the limit $c_f:=\lim_F f(F)/|F|$ exists. Equivalently, for any F\o lner sequence $(F_n)$ of $G$, the limit $\lim_{n \to \infty} \frac{f(F_n)}{|F_n|}$ exists and is independent of the choice of $(F_n)$.
\end{lemma}

We call such $c_f$ the \textbf{Ornstein--Weiss limit of $f$} or the \textbf{F\o lner limit of $f$}.

\subsection{Thickened infimum mean and lower envelope}

\begin{definition}
    For any function $f: \FF(G) \to \RR$ and $K \in \FF(G)$, define
    \[
    \alpha_f(K)=\inf_{F\in\FF(G)}\frac{f(KF)}{|F|}.
    \]
    We call the induced function $\alpha_f$ the \emph{thickened infimum mean} of $f$.
\end{definition}

It is clear that $\alpha_f(\{e\}) \leq c_f$. The reverse inequality can fail even when $f$ is monotone, as illustrated below.

\begin{example}\label{ex:bare-infimum}
Let $G=\ZZ\times(\ZZ/3\ZZ)$. For $F\in\mathcal{F}(G)$ and $j\in\ZZ$, set
$F_j=\{a\in\ZZ/3\ZZ:(j,a)\in F\}$, and define
\[
f(F)=\sum_{j\in\ZZ}\left\lceil\frac{|F_j|}{2}\right\rceil.
\]
Then $f$ is right-invariant, subadditive, and monotone, but
\[
 \alpha_f(\{e\})=\frac12
 < c_f=\frac23.
\]
\end{example}

\begin{proof}
From the union $F=\bigsqcup_{j \in \ZZ} \{(j, a): a \in F_j\}$, we see that $f$ is real-valued. By definition it is easy to see that $f$ is right-invariant and monotone. The subadditivity follows from
\[
 \left\lceil\frac{|A_j\cup B_j|}{2}\right\rceil
 \le\left\lceil\frac{|A_j|+|B_j|}{2}\right\rceil
 \le\left\lceil\frac{|A_j|}{2}\right\rceil
     +\left\lceil\frac{|B_j|}{2}\right\rceil
\]
for any $A,B\in\mathcal{F}(G)$.
Note that $f(F)\ge |F|/2$ and equality holds when $F$ consists of two points in one fiber. It follows that $\alpha_f(\{e\})=\frac12$. Consider the F\o lner sequence
\[
 F_n=([-n,n]\cap\ZZ)\times(\ZZ/3\ZZ).
\]
Then it is readily computed that $c_f=2/3$.
\end{proof}

In this example finite thickening illustrates a particularly simple effect. Consider the projection from $G$ to the first coordinate set $\ZZ$. For $K=\{0\}\times(\ZZ/3\ZZ)$, the set $KF$ fills every nonempty fiber of $F$. If $b(F)$ is the number of these fibers, then $f(KF)=2b(F)$ and $|F|\le3b(F)$. Consequently $\alpha_f(K)\geq2/3$. Taking a set $F$ with complete fibers, the reverse inequality follows. It turns out that a finite enlargement removes the low ratio witnessed by a partially filled fiber.

\begin{definition}
    For any function $f \colon \FF(G) \to [0, +\infty)$, define its \textbf{lower envelope} by
    \[
    \fd(A)=\inf\{f(B): \ A\subseteq B \in \FF(G)\}.
    \]
\end{definition}

\begin{lemma}\label{lem:envelope}
For any function $f \colon \FF(G) \to [0, +\infty)$, its lower envelope $\fd$ is the largest monotone function bounded above by $f$. Moreover, if $f$ is right-invariant (resp.\ subadditive), so is $\fd$.
\end{lemma}

\begin{proof}
By definition it is clear that $\fd(A)\le f(A)$ for any $A \in \FF(G)$ and $\fd$ is monotone. If $h$ is monotone and $h\le f$, then for every finite $B\supseteq A$ we have $h(A)\le h(B)\le f(B)$. Infimizing over $B$ gives $h(A)\le\fd(A)$.

For right-invariance: for $s\in G$, since $B\mapsto Bs$ is a bijection of $\FF(G)$,
\[
\fd(As)=\inf_{B\supseteq As}f(B)=\inf_{Bs^{-1}\supseteq A}f(Bs^{-1})=\inf_{B'\supseteq A}f(B')=\fd(A).
\]
For subadditivity, given $A_1,A_2\in\FF(G)$ and $\varepsilon>0$, choose $B_i\supseteq A_i$ with $f(B_i)\le \fd(A_i)+\varepsilon$. Then $B_1\cup B_2\supseteq A_1\cup A_2$, so
\[
\fd(A_1\cup A_2)\le f(B_1\cup B_2)\le f(B_1)+f(B_2)\le \fd(A_1)+\fd(A_2)+2\varepsilon.
\]
Letting $\varepsilon\to0$ gives the claim.
\end{proof}

\subsection{Mean dimension and its relative version}

Let $X$ be a compact metrizable space. The \emph{join} $\UU \vee \VV$ of two finite open covers $\UU$ and $\VV$ is defined as the collection of $U\cap V$ for all $U \in \UU$ and $V \in \VV$. $\UU$ is called a \emph{refinement} of $\VV$, denoted by $\UU \succ \VV$, if each element of $\UU$ sits inside some element of $\VV$. The \emph{order of $\UU$} is defined as
\[
\ord(\UU): =\max_{x \in X}|\{U \in \UU: x \in U \}|-1.
\]
Denote by $D(\UU)$ the minimal $\ord(\VV)$ for $\VV$ ranging over all finite open covers of $X$ refining $\UU$.

When $G \curvearrowright X$ is a continuous action by an amenable group $G$, each finite subset $F \subseteq G$ induces a finite open cover $\UU^F:=\vee_{s \in F} s^{-1}\UU$. Then the function sending $F \in \FF(G)$ to $D(\UU^F)$ is right-invariant and subadditive. According to Lemma \ref{OW}, the quantity
\[
\mdim(\UU):=\lim_F \frac{D(\UU^F)}{|F|}
\]
is well-defined.

\begin{definition}\label{mdim}
    The \emph{mean dimension} of $G \curvearrowright X$ is defined as
    \[
    \mdim(X):=\sup_{\UU} \mdim(\UU)
    \]
    for $\UU$ ranging over all finite open covers of $X$.
\end{definition}

Now we use the notion of $\varepsilon$-embeddings to introduce the notion of mean dimension on fibers of factor maps.
Recall that a factor map $\pi \colon X \to Y$ is a continuous $G$-equivariant surjective map between compact metrizable $G$-systems. For a compatible metric $d$ on $X$, write
\[
d_E(x,x')=\max_{g\in E}d(gx,gx')
\]
for every $E \in \FF(G)$.
For a closed subset $K \subseteq X$ (not necessarily $G$-invariant), denote by $\Widim_\varepsilon(K,d_E)$ the least dimension of a finite polyhedron admitting a continuous map from $K$ whose fibers have $d_E$-diameter less than $\varepsilon$.
For a fixed \Fol\ sequence $\mathcal F=(F_n)$, set
 $$\underline{\mdim}(K, \FF)=\sup_{\varepsilon>0}\varliminf_{n \to \infty}\frac{\Widim_\varepsilon(K,d_{F_n})}{|F_n|},$$
 and 
 $$\overline{\mdim}(K, \FF)=\sup_{\varepsilon>0}\varlimsup_{n \to \infty}\frac{\Widim_\varepsilon(K,d_{F_n})}{|F_n|}.$$
If $\varepsilon$ is fixed, we write $\underline{\mdim}_\varepsilon(K, \FF)$ and $\overline{\mdim}_\varepsilon(K, \FF)$ for the limit inferior and limit supermum, respectively.

\begin{definition}
  We define the \emph{relative mean dimension of $\pi$} as
  \[
  \mdim(\pi)=\sup_{\varepsilon>0}\lim_n
  \frac{\sup_{y\in Y}\Widim_\varepsilon(\pi^{-1}(y),d_{F_n})}{|F_n|}.
  \]
\end{definition}

In light of the Ornstein--Weiss lemma \ref{OW} the above limit exists and is independent of $\mathcal F$.
Moreover the resulting dimension is independent of the choice of compatible metrics.

\section{Proof of Theorem \ref{thm:main}}

This section focuses on the proof of Theorem \ref{thm:main} using the quasi-tiling lemma for amenable groups and the notion of monotone envelope.

\begin{lemma}[Uniform finite completion]\label{lem:completion}
For every finite $L \subseteq G$ and every $\delta>0$, there exists $K \in \FF(G)$ with $e\in K$ such that each $F\in\FF(G)$ admits an $(L, \delta)$-invariant set
$A_F\in\FF(G)$ such that
\[
 F\subseteq A_F\subseteq KF.
\]
\end{lemma}

\begin{proof}
Let $\varepsilon > 0$ with $2\varepsilon |L| < \delta/2$.
By Lemma \ref{lem:OW} there exist $(L, \delta/2)$-invariant shapes $S_1, \dots, S_q$ with coverage error $\varepsilon$. Set $K =\cup_{i=1}^q S_iS_i^{-1}$.

Fix an arbitrary $F \in \FF(G)$. We now seek the desired $A_F$. Choose a sufficiently invariant $\Omega \in \FF(G)$ so that the quasi-tiling lemma applies. Then $\Omega$ admits a quasi-tiling $\mathcal{T}=\{S_ic: i=1, \dots, q,\ c \in C_i\}$ such that
\[
|\Omega \setminus \sqcup_{T \in \TT}T | < \varepsilon |\Omega|.
\]

Put $W=\sqcup_{T \in \TT} T$. Counting the pairs $(g, s) \in F\times \Omega$ for which $gs \notin W$, we obtain
\begin{align*}
    \sum_{s \in \Omega}|Fs\setminus W|&=\sum_{g \in F} |g\Omega\setminus W|\\
    & \leq \sum_{g \in F} (|g\Omega\setminus \Omega|+|\Omega\setminus W|) \leq 2\varepsilon |F||\Omega|.
\end{align*}
It follows that there exists some $s_0 \in \Omega$ such that $|F\setminus Ws_0^{-1}| \leq 2\varepsilon |F|$. Denote by $\mathcal{T}s_0^{-1}$ the collection $\{Ts_0^{-1}: T \in \TT\}$. Put
\[
V=\bigsqcup_{T \in \TT s_0^{-1},\ T\cap F \neq \emptyset} T
\]
and define
$A_F =V \cup (F\setminus V).$

We now verify that $A_F$ is the desired set.
By the construction of $V$, we have $F\setminus V =F \setminus Ws_0^{-1}$.
If $sd \in S_ic_is_0^{-1}\cap F$ for some $s \in S_i$ and $c_i \in C_i$, then for any $t \in S_i$, we have
\[
td=ts^{-1}(sd) \in KF.
\]
It implies that $V \subseteq KF$ and hence $F \subseteq A_F \subseteq KF$.
On the other hand, since $V$ is a pairwise disjoint union, we have
\[
|LV\setminus V| \leq \sum_{T \in \TT s_0^{-1},\ T\cap F\neq \emptyset} |LT\setminus T| < \frac{\delta}{2} \sum_{T \in \TT s_0^{-1},\ T\cap F\neq \emptyset} |T| =\frac{\delta}{2} |V|.
\]
By the assumption on $\varepsilon$ we then obtain
\begin{align*}
    |LA_F\setminus A_F| & \leq |LV\setminus V|+|L(F\setminus V)|\\
    & < \frac{\delta}{2}|V| +|L||F\setminus V|\\
    & \leq \frac{\delta}{2}|V| +|L|\cdot 2\varepsilon|F| \leq \delta|A_F|.
\end{align*}
\end{proof}

\begin{lemma}[Preservation of the F\o lner limit]\label{lem:preserve}
Let $G$ be countably infinite and amenable, and let $f \colon \FF(G) \to \RR$ be a right-invariant and subadditive function. Then $c_f=c_{\fd}$.
\end{lemma}

\begin{proof}
Since $\fd\leq f$, it is clear that $c_{\fd} \leq c_f$. It suffices to show the reverse. Fix $\varepsilon>0$. Applying Lemma \ref{OW} to $\fd$, there exist finite $L\subseteq G$ and $0<\delta<1$ such that every $(L,\delta)$-invariant $T$ satisfies
\[
 \fd(T)\le(c_{\fd}+\varepsilon)|T|.
\]
By Lemma \ref{lem:OW} there exist $(L, \delta)$-invariant shapes $S_1,\ldots,S_q$ with coverage error $\varepsilon$.
Choose a finite superset $B_i\supseteq S_i$ for each $i$ with
\[
 f(B_i)\le\fd(S_i)+\varepsilon|S_i|.
\]
It follows that
\[
 f(B_i)\le(c_{\fd}+2\varepsilon)|S_i|.
\]

Next let $F$ be a sufficiently invariant subset of $G$ so that Lemma \ref{lem:OW} applies. Then we have $|F\setminus \sqcup_{i=1}^q S_iC_i| \leq \varepsilon |F|$ for some $C_i \subseteq G$. Write
\[
J=\{(i,c):1\le i\le q,\ c\in C_i\}, \quad\text{and}\quad I=\{(i,c)\in J:  B_ic\subseteq F\}.
\]
Set
\[
 R=F\setminus\bigcup_{(i,c)\in I}S_ic,
 \quad\text{and}\quad
 D=\bigcup_{i=1}^q B_iS_i^{-1}.
\]
For any $(i, c) \in J\setminus I$, there exists $bc \notin F$ for some $b \in B_i$ and $c \in C_i$. Then for any $x =sc \in S_ic$, we have
\[
(bs^{-1})x=bc \in Dx\setminus F.
\]
That means $\bigsqcup_{(i,c) \in J\setminus I} S_ic \subseteq \{x \in F: Dx \nsubseteq F \}$.
Thus, as $F$ is sufficiently invariant, we have
\[
|R| \leq |F\setminus \sqcup_{(i,c) \in I} S_ic| \leq \varepsilon|F| +\sum_{s \in D} |sF\setminus F| \leq 2\varepsilon |F|.
\]

By definition of $I$, every enlarged tile $B_ic$ for $(i, c) \in I$ lies inside $F$. Thus we have
\[
 F=R\cup\bigcup_{(i,c)\in I}B_ic.
\]

Let $M=f(\{e\})$. Then, as $F$ is sufficiently invariant, we have
\begin{align*}
 f(F)
 &\le f(R)+\sum_{(i,c)\in I}f(B_ic)\nonumber\\
 &\le M|R|+(c_{\fd}+2\varepsilon)\sum_{(i,c)\in I}|S_i|\nonumber\\
 &\le 2M\varepsilon |F|+(c_{\fd}+2\varepsilon)|F|.
\end{align*}
Here if $R$ is empty, we ignore the term $f(R$).
Dividing by $|F|$ and taking a F\o lner limit proves
\[
 \lim_F \frac{f(F)}{|F|}\le c_{\fd}+2\varepsilon+2M\varepsilon.
\]
Letting $\varepsilon\to0$ gives $c_f\le c_{\fd}$.
\end{proof}

\begin{proof}[Proof of Theorem~\ref{thm:main}]
We shall prove that for every $\varepsilon>0$ there exists a finite $K_0\ni e$ such that
\[
 c_f-\varepsilon\le\alpha_f(K)\le c_f
 \quad\text{whenever }K_0\subseteq K \in \FF(G).
\]
Thus $\alpha_f(K)$ converges to $c_f$ in the directed set of finite subsets containing $e$, ordered by inclusion.

Fix a F\o lner sequence $(F_n)$ of $G$. For each $e \in K \in \FF(G)$, the sequence $(KF_n)$ is again a F\o lner sequence. By amenability we have $|KF_n|/|F_n| \to 1$. Thus
\[
\alpha_f(K) \leq \lim_{n \to \infty} \frac{f(KF_n)}{|F_n|}=\lim_{n \to \infty} \frac{f(KF_n)}{|KF_n|}\cdot \frac{|KF_n|}{|F_n|}=c_f.
\]

Now we show the hard direction. Fix $\varepsilon > 0$. By definition of $c_{\fd}$, there exist $e \in L \in \FF(G)$ and $\delta > 0$ such that
\[
  c_{\fd} \leq \fd(F')/|F'| +\varepsilon/2
\]
whenever $F' \in \FF(G)$ is $(L, \delta)$-invariant.
Applying Lemma \ref{lem:completion} to $(L, \delta)$, there exists $e \in K_0 \in \FF(G)$ such that every $F \in \FF(G)$ admits an $(L, \delta)$-invariant subset $A_F \in \FF(G)$ such that
\[
F \subseteq A_F \subseteq K_0F.
\]
By definition of $\alpha_{\fd}(K_0)$, there exists $F_0 \in \FF(G)$ with
\[
\fd(K_0F_0) /|F_0|  \leq \alpha_{\fd}(K_0) +\varepsilon/2.
\]
Using the monotonicity of $\fd$ and Lemma \ref{lem:preserve}, for any $K_0 \subseteq K \in \FF(G)$, we obtain
\begin{align*}
    c_f & =c_{\fd}\\
    & \leq \fd(A_{F_0})/|F_0| +\varepsilon/2 \\
    & \leq \fd(K_0{F_0})/|F_0| +\varepsilon/2 \\
    & \leq \alpha_{\fd}(K_0) +\varepsilon/2+\varepsilon/2 \\
    & \leq \alpha_{\fd}(K) +\varepsilon \\
    & \leq \alpha_f(K) +\varepsilon
\end{align*}
as desired.
\end{proof}

Lemma \ref{lem:completion} also gives a complete estimate which will be essential for the fiber formula in the next section.

\begin{corollary}[Completion estimate]\label{cor:completion-bound}
Let $\varphi:\FF(G)\to \RR$ be a function that is monotone, right-invariant, and subadditive, with the \Fol\ limit $c$.
Then for every $\delta>0$, there exists $e \in K \in \FF(G)$ such that
\[
 \varphi(R)\le(c+\delta)|KR|
\]
for any $R\in\FF(G)$.
\end{corollary}

\begin{proof}
Uniform convergence gives an $L \in \FF(G)$ such that $\varphi(B)\le(c+\delta)|B|$
whenever $B$ is $(L, \delta')$-invariant for some $\delta' > 0$ sufficiently small.
Applying Lemma~\ref{lem:completion} to $(L, \delta')$, there exists an $(L, \delta')$-invariant set $A_R$ with $R\subseteq A_R\subseteq KR$. By monotonicity, we obtain
\[
\varphi(R)\le \varphi(A_R)\le(c+\delta)|A_R| \leq (c+\delta)|KR|.
\]
\end{proof}

\section{Relative mean dimension and fibers}\label{sec:fibers}

We now apply Corollary \ref{cor:completion-bound} to prove Theorem \ref{thm:fibers-intro}.
Throughout this section, $\pi:X\to Y$ is a factor map between nonempty compact metrizable $G$-spaces. The metric $d$ is a compatible with the topology of $X$.

\subsection{Width functions and tempered covering}

The following lemma is implicit in the proof of \cite[Proposition 1.1]{T25}. For the reader's convenience, we present a proof.

\begin{lemma}\label{lem:width}
Fix $\varepsilon>0$ and $E, F \in \FF(G)$, and put
\[
 \varphi_E(y)=\Widim_\varepsilon(\pi^{-1}(y),d_E),\qquad
 \psi(E)=\sup_{y\in Y}\varphi_E(y).
\]
Then the function $y\mapsto \varphi_E(y)$ is upper semicontinuous, and
\[
 \varphi_{E\cup F}(y)\le \varphi_E(y)+\varphi_F(y),\quad
 \varphi_{Es}(y)=\varphi_E(sy)
\]
for any $s \in G$.
\end{lemma}

\begin{proof}
It suffices to prove upper semicontinuity. Take an $(\varepsilon, d_E)$-embedding $f:\pi^{-1}(y)\to P$ with $\dim P=\varphi_E(y)$.
A finite polyhedron is an absolute neighborhood retract, so $f$ can be extended to a continuous map $g: V \to P$ for some open set $V$ containing $\pi^{-1}(y)$ in $X$. Shrinking $V$ sufficiently, we obtain that $g$ remains an $(\varepsilon, d_E)$-embedding (otherwise, some sequences approaching $\pi^{-1}(y)$ would give points $x,x'\in \pi^{-1}(y)$ with $f(x)=f(x')$ and $d_E(x,x')\ge\varepsilon$, a contradiction).
Choose a neighborhood $W$ of $y$ with $\pi^{-1}(W)\subseteq V$.
Then the restriction $g|_{\pi^{-1}(W)}$ shows that $\varphi_E(z)\le \varphi_E(y)$ for $z\in W$.
\end{proof}

\begin{definition}\label{def:tempered}
A sequence $(F_n)$ of nonempty finite subsets of $G$ is called \textbf{tempered} if some $C\ge1$ satisfies
\begin{equation}\label{eq:tempered}
 \left|\bigcup_{k<n}F_k^{-1}F_n\right|\le C|F_n|
 \qquad(n\ge1).
\end{equation}
\end{definition}

The tempered F\o lner sequence is essential in Lindenstrauss' covering arguments to prove the pointwise convergence theorem for actions of amenable groups \cite{Lin01}.
Here we also need this condition to do an elementary selection estimate in the following lemma. The key is to count rejected centers separately according to whether their tiles meet a selected tile of larger index.

\begin{lemma}[Tempered covering selection]\label{lem:covering}
Let $\FF=(F_i)$ be a tempered F\o lner sequence satisfying (\ref{eq:tempered}). Let $S \in \FF(G)$ and $N \colon S \to \NN$ be any function. Fix $0 < \eta < 1$. Then there are $c_1, \dots, c_r \in S$ such that the associated tiles $T_j=F_{N(c_j)}c_j$ and their union $U=\cup_{j=1}^r T_j$ satisfy
\begin{equation}\label{eq:covering bound}
   \sum_j|T_j|\le\frac{|U|}{1-\eta} \quad\text{and}\quad
 |U|\geq \frac{1-\eta}{C+\eta^{-1}}|S|.
\end{equation}
\end{lemma}

\begin{proof}
List $S$ as $\{c^{(1)}, \dots, c^{(m)}\}$ such that $(N(c^{(i)}))_i$ is nonincreasing. Put $c_1=c^{(1)}$. Select the smallest $i$ such that $c_2=c^{(i)}$ satisfies
$|F_{N(c_2)}c_2\cap F_{N(c_1)}c_1| < \eta |F_{N(c_2)}|$.
Inductively select the smallest $i$ such that $c_r=c^{(i)} \in S$ satisfies
\[
|F_{N(c_r)}c_r\cap \cup_{j=1}^{r-1}T_j| < \eta |F_{N(c_r)}|
\]
and
$|F_{N(c)}c \cap \cup_{j=1}^r T_j| \geq \eta|F_{N(c)}|$
for any $c \in S$. Then terminate the selection.

Consider $D_j=T_j\setminus \cup_{i < j} T_i$. Then $U=\sqcup_j D_j$ and $|D_j| \leq (1-\eta)|T_j|$ by the selection rule. Thus $|U|=\sum_j |D_j| \geq (1-\eta)\sum_j|T_j|$, and the first estimate follows.

To give the second estimate, from the first estimate it suffices to show
\[
|S| \leq (C+\eta^{-1})\sum_j |T_j|.
\]
Partition $S$ as $S=S_> \sqcup S_0$ where $S_>$ consists of those $c \in S$ such that $F_{N(c)}c\cap T_j\neq \emptyset$ for some $T_j$ with $N(c_j) > N(c)$.
For any $c \in S_>$, it can be written as
\[
c =a^{-1}u \in F_{N(c)}^{-1}T_j \subseteq \cup_{k< N(c_j)}F_k^{-1}F_{N(c_j)}c_j
\]
for some $a \in F_{N(c)}$ and tile $T_j$.
Applying the tempered condition (\ref{eq:tempered}), it follows that
\[
|S_>| \leq \sum_j |\cup_{k< N(c_j)}F_k^{-1}F_{N(c_j)}| \leq C\sum_j|F_{N(c_j)}|=C\sum_j |T_j|.
\]

It remains to show $|S_0| \leq \eta^{-1}\sum_j|T_j|$. Partition $S_0$ as $S_0=\sqcup_{n\geq 1} S_{0,n}$ for
$S_{0, n}=\{c \in S_0: N(c)=n\}$. Put $U_n=\cup_{N(c_j)=n} T_j$.

\textbf{Claim:} For any $n\geq 1$ and $c \in S_{0,n}$, $|F_nc\cap U_n| \geq \eta|F_n|$.

Note that each $x \in U_n$ admits at most $|F_n|$ centers $c \in S_{0,n}$ such that $x \in F_nc$. Thus
$\sum_{c \in S_{0,n}}|F_nc\cap U_n| \leq |F_n||U_n|$.
Combining this with the Claim, we get $|S_{0,n}| \leq \eta^{-1}|U_n|$. Summing over $n$ yields
\[
|S_0| \leq \eta^{-1}\sum_{n \geq 1}|U_n| \leq \eta^{-1}\sum_j |T_j|.
\]

\textit{Proof of Claim:} For any $c \in S_{0,n}$, if $c$ is selected as some tiling center $c_j$, then $F_nc=T_j \subseteq U_n$ and hence the estimate follows. Otherwise, we have
\[
|F_nc\cap U| \geq \eta|F_n|.
\]
Since $c \in S_0$, one gets $F_nc\cap T_j =\emptyset$ for these $j$ with $N(c_j) > n$. Moreover, since $c$ is not selected, one has $n = N(c) \leq N(c_j)$
for any $j=1,\dots, r$. It follows that $F_nc\cap U=F_nc\cap U_n$ and hence
$|F_nc\cap U_n| \geq \eta|F_n|$.
\end{proof}

\subsection{Proof of the fiber formula}

\begin{proof}[Proof of Theorem~\ref{thm:fibers-intro}]
For each $\varepsilon>0$, it suffices to prove
\[
\lim_{n \to \infty}\frac{\sup_y\Widim_\varepsilon(\pi^{-1}(y),d_{F_n})}{|F_n|}
 \leq\sup_y\varliminf_{n \to \infty}\frac{\Widim_\varepsilon(\pi^{-1}(y),d_{F_n})}{|F_n|}.
\]
Fix $\eta \in (0, 1)$ and $\delta > 0$.
Using the notation in Lemma \ref{lem:width}, write
\[
a=\sup_y\varliminf_{n \to \infty}\frac{\varphi_{F_n}(y)}{|F_n|} \quad\text{and}\quad b=\lim_{n \to \infty}\frac{\psi(F_n)}{|F_n|}.
\]
By Corollary \ref{cor:completion-bound}, there exists $e \in K \in \FF(G)$ such that for any $R \in \FF(G)$,
\begin{equation}\label{eq: R bound}
    \psi(R) \leq (b+\delta)|KR|.
\end{equation}

Put $\partial_K E=KE\Delta E$ for every $E \in \FF(G)$ and $\theta=\delta(1+\frac{1}{1-\eta})^{-1}$. Amenability admits a $p \in \NN$ such that
\[
|\partial_KF_n| \leq \theta |F_n|
\]
for any $n\geq p$. For each $y \in Y$, by definition of $a$, there exists $n=n(y) \geq p$ such that
\[
  \varphi_{F_n}(y) < (a+\delta)|F_n|.
\]
By Lemma \ref{lem:width}, $\varphi_{F_n}(\cdot)$ is upper semicontinuous. Thus there exists an open neighborhood of $y$ such that the above estimate holds for all points of this neighborhood. By compactness there exists $q \geq p$ such that for any $y' \in Y$, there exists $n =n(y') \in [p, q]$ such that
\begin{equation}\label{upper estimate}
    \varphi_{F_n}(y') < (a+\delta)|F_n|.
\end{equation}

Now take $N \geq q$ sufficiently large such that the set
\[
S:=\{c \in F_N: F_nc \subseteq F_N \ \text{for any}\ n \in [p, q]\}
\]
satisfies $|S| \geq |F_N|/2$.
Fix $y \in Y$. For each $c \in S$, applying (\ref{upper estimate}) to $y'=cy$, there exists $N(c) \in [p, q]$ such that
\begin{equation}\label{eq: fiber bound}
    \varphi_{F_{N(c)}}(cy) < (a+\delta)|F_{N(c)}|.
\end{equation}
Write $\rho= \frac{1-\eta}{C+\eta^{-1}}$. Applying Lemma \ref{lem:covering} to such an index function $N \colon S \to [p, q]$, we obtain some selected tiles $\{T_j=F_{N(c_j)}c_j\}_{j=1}^r$ such that their union $U$ satisfies (\ref{eq:covering bound}).

Write $M=\max\{|T_j|: j \in [p, q]\}$. Consider the minimal $s$ such that $|T_1\cup \dots \cup T_s| \geq \frac{\rho}{2}|F_N|$ and put $V=T_1\cup \dots \cup T_s$.
By the selection rule in the proof of Lemma \ref{lem:covering}, we have
\[
|V|=\sum_{j=1}^s |T_j\setminus (T_1\cup \dots \cup T_{j-1})| \geq (1-\eta)\sum_{j=1}^s|T_j|.
\]
Meanwhile,
\[
\frac{\rho}{2}|F_N| \leq |V| \leq |T_1\cup \dots \cup T_{s-1}|+|T_s|< \frac{\rho}{2}|F_N|+|T_s| \leq \frac{\rho}{2}|F_N|+M.
\]

Put $R=F_N\setminus V$.

\textbf{Claim:} $|\partial_KR| \leq \delta |F_N|$.

Therefore, combining estimates (\ref{eq: R bound}) with (\ref{eq: fiber bound}), we have
\begin{align*}
    \varphi_{F_N}(y) &\leq \varphi_V(y) +\varphi_R(y) \\
    & \leq \sum_{j=1}^s \varphi_{T_j}(y) +\psi(R) \\
    &\leq (a+\delta) \sum_{j=1}^s|T_j| +(b+\delta)|KR|\\
    &\leq \frac{a+\delta}{1-\eta}|V|+(b+\delta)(|F_N|-|V|+|\partial_KR|)\\
    & \leq \frac{a+\delta}{1-\eta}\left(\frac{\rho}{2}|F_N|+M\right) +(b+\delta)\left(1-\frac{\rho}{2}+\delta\right)|F_N|.
\end{align*}
Dividing both sides by $|F_N|$, we obtain
\[
\frac{\psi(F_N)}{|F_N|} \leq \frac{a+\delta}{1-\eta}\left(\frac{\rho}{2}+\frac{M}{|F_N|}\right) +(b+\delta)\left(1-\frac{\rho}{2}+\delta\right).
\]
Taking the limit then gives
\[
b \leq \frac{a+\delta}{1-\eta}\cdot\frac{\rho}{2}+(b+\delta)\left(1-\frac{\rho}{2}+\delta\right).
\]
Letting $\delta$ tend to $0$ gives
\[
b\leq \frac{a}{1-\eta}\cdot\frac{\rho}{2}+b\left(1-\frac{\rho}{2}\right).
\]
It follows that $b \leq \frac{a}{1-\eta}$ for any $\eta \in (0, 1)$.

\textit{Proof of Claim:}
Note that for each $k \in K$, we have
\[
kR\Delta R \subseteq (kF_N\Delta F_N) \cup (kV\Delta V) \subseteq (kF_N\Delta F_N) \cup \bigcup_{j=1}^s(kT_j\Delta T_j).
\]
It follows that $\partial_KR \subseteq \partial_KF_N\cup \bigcup_{j=1}^s \partial_KT_j$ and hence
\begin{align*}
    |\partial_KR|&\leq |\partial_KF_N|+\sum_{j=1}^s|\partial_KT_j|\\
    & \leq \theta|F_N|+\theta\sum_{j=1}^s |T_j|\\
    &\leq \theta\left(1+\frac{1}{1-\eta}\right)|F_N|=\delta|F_N|.
\end{align*}
\end{proof}

\section{A counterexample without temperedness}

In this section we provide an example to show that a non-tempered F\o lner sequence may induce distinct limit superior and limit inferior on fibers.
The construction produces two distinct limiting densities, and a non-tempered sequence detects both densities.

\begin{proposition}
There exist a factor map $\pi:X\to Y$ between compact metrizable
$\ZZ$-systems, a non-tempered F{\o}lner sequence $\FF=(F_m)$ in $\ZZ$,
and numbers $0<q<p<1$ such that
\[
\underline{\mdim}(\pi^{-1}(y), \FF)=q,\qquad
\overline{\mdim}(\pi^{-1}(y), \FF)=p
\quad\text{for every }y\in Y.
\]
In particular, $\mdim(X)=\mdim(\pi)=p$.
\end{proposition}

\begin{proof}
We shall use a nested intersection of subshifts of block type $Y_n$ in $\{0, 1\}^\ZZ$ to construct $Y$ and define
\[
X:=\{(y, v) \in Y\times [0,1]^\ZZ: v_j \leq y_j \ \text{for every}\ j\in \ZZ\}
\]
carrying the actions by right shift:
\[
\sigma(y, v)=(y_{j+1}, v_{j+1})_{j \in \ZZ}.
\]
The factor map $\pi$ is then defined as the natural projection.

To specify $Y_n$ we first design binary words with distinct limit densities. Set
\[
A_0=1,\qquad B_0=0, \qquad k_n=2^{n+3},
\]
and recursively define
\[
A_{n+1}=A_n^{\,k_n}B_n,\qquad
B_{n+1}=B_n^{\,k_n}A_n.
\]
Here $A_n^{\,k_n}$ means $k_n$ consecutive copies of $A_n$. Clearly $A_n$ and $B_n$ have a common word length $\ell_n$, and
\[
\ell_0=1, \qquad \ell_{n+1}=(k_n+1)\ell_n \to +\infty.
\]
Denote by $p_n$ and $q_n$ the proportions of the digit $1$ in $A_n$ and $B_n$ respectively. Then
\begin{equation}\label{density}
    p_{n+1}=\frac{k_n\ell_np_n+\ell_nq_n}{\ell_{n+1}}=\frac{k_np_n+q_n}{k_n+1},\quad
q_{n+1}=\frac{k_nq_n+p_n}{k_n+1}.
\end{equation}

\textbf{Claim 1:} $(p_n)$ decreases to some $p$ and $(q_n)$ increases to some $q$, and $0 < q < p < 1$.

For every integer $n \in \NN$ and $0 \leq s < \ell_n$, put
\[
Y_{n,s}
:=
\left\{
y\in\{0,1\}^{\ZZ}:
y|_{[s+j\ell_n,\;s+(j+1)\ell_n)}
\in\{A_n,B_n\}\ \text{for all }j\in\ZZ
\right\}, \ Y_n:=\bigcup_{s=0}^{\ell_n-1}Y_{n,s},
\]
and define
\[
Y:=\cap_{n \geq 1} Y_n.
\]
Then $Y_n$ is the subshift of block type in $\{0, 1\}^\ZZ$ associated with the pair $(\ell_n, \{A_n, B_n\})$ (see \cite[Section 7.5]{C15}).

Equip $X$ with a metric $d$ defined via
\[
d\bigl((y,v),(y',v')\bigr)
=\sup_{j\in\ZZ}2^{-|j|}
\max\{|y_j-y'_j|,\ |v_j-v'_j|\}.
\]
Then the induced metric topology coincides with the product topology on $X$.

To specify the F\o lner sequence $\FF=(F_m)$, we consider the integer intervals
\[
F_{n,t}=\{t,t+1,\ldots,t+\ell_n-1\},
\qquad t=0,1,\ldots,2\ell_{n+1}.
\]
Then $(F_m)$ is obtained by enumerating pairs $(n, t)$ lexicographically, i.e.
\[
(F_m)_m=(F_{0, 0}, F_{0, 1}, \dots, F_{0, 2\ell_1}, F_{1, 0}, \dots, F_{1, 2\ell_2}, \dots).
\]
Since $(F_m)$ consists of intervals of length tending to infinity, it is a F\o lner sequence.

Fix $y \in Y$ and $0 < \varepsilon < 1$. It suffices to show
\[
\underline{\mdim}_\varepsilon(\pi^{-1}(y), \FF)=q \quad\text{and}\quad
\overline{\mdim}_\varepsilon(\pi^{-1}(y), \FF)=p.
\]

To estimate $\Widim_\varepsilon(\pi^{-1}(y), d_I)$ for every finite integer interval $I \subseteq \ZZ$, we consider
\[
S_y(I):=\{j \in I: y_j \neq 0\}.
\]
Then $|S_y(I)|=\sum_{j \in I} y_j$. Choose an integer $R$ sufficiently large such that $2^{-R} < \varepsilon$.

\textbf{Claim 2:} $|S_y(I)| \leq \Widim_\varepsilon(\pi^{-1}(y), d_I) \leq |S_y(I)| +2R$ and for every $r \in \NN$,
\[
q_r|I| -2\ell_r \leq |S_y(I)| \leq p_r|I|+2\ell_r.
\]

Therefore,
\[
\underline{\mdim}_\varepsilon(\pi^{-1}(y), \FF) =\varliminf_{m \to \infty} \frac{|S_y(F_m)|}{|F_m|} \geq q_r
\]
and
\[
\overline{\mdim}_\varepsilon(\pi^{-1}(y), \FF) =\varlimsup_{m \to \infty} \frac{|S_y(F_m)|}{|F_m|} \leq p_r.
\]
By Claim 1, we obtain
\[
q \leq \underline{\mdim}_\varepsilon(\pi^{-1}(y), \FF) \leq \overline{\mdim}_\varepsilon(\pi^{-1}(y), \FF) \leq p.
\]

On the other hand, by the construction of $A_{n+1}$ and $B_{n+1}$, there exists $t_n \in \{0, \dots, 2\ell_{n+1}\}$ such that
\[
y|_{[t_n, t_n +\ell_n)}=B_n
\]
and hence $S_y(F_{n, t_n})=q_n\ell_n=q_n|F_{n, t_n}|$. Thus
\[
\varliminf_{m \to \infty} \frac{|S_y(F_m)|}{|F_m|} \leq \lim_{n \to \infty }q_n=q.
\]
Similarly we obtain $\varlimsup_{m \to \infty} \frac{|S_y(F_m)|}{|F_m|} \geq p$. It follows that
\[
\underline{\mdim}(\pi^{-1}(y), \FF)=q < p= \overline{\mdim}(\pi^{-1}(y), \FF).
\]
Since $Y$ is zero-dimensional, we have $\mdim(Y)=0$. By \cite[Theorem 1.5]{T25} and Theorem \ref{thm:fibers-intro}, 
\[
\mdim(X)=\mdim(\pi)=\sup_{y \in Y} \overline{\mdim}(\pi^{-1}(y), \FF)=p,
\]
which forces that $\FF$ is not tempered (this can also be checked directly).

\medskip
\textbf{Proof of Claim 1:} From equalities (\ref{density}), we have $p_n+q_n=1$ and
\[
p_{n+1}-q_{n+1}=\frac{k_n-1}{k_n+1}(p_n-q_n)=\prod_{j=0}^n\frac{k_j-1}{k_j+1}.
\]
Since $p_0-q_0=1$, we have $p_n > q_n$ for all $n \in \NN$. Moreover, from
\[
p_{n+1}-p_n=-\frac{p_n-q_n}{k_n+1},
\]
we see that $(p_n)$ decreases to some $p$ and hence $(q_n)$ increases to some $q$.

On the other hand, a lower bound of $p_{n+1}-q_{n+1}$ can be estimated as
\[
\prod_{j=0}^n\left(1-\frac{2}{k_j+1}\right) \geq 1-\sum_{j=0}^n \frac{2}{k_j+1} \geq 1-\sum_{j=0}^n \frac{2}{2^{j+3}} > \frac{1}{2}.
\]
Letting $n$ tend to infinity, we obtain $p-q \geq 1/2$. From $p \leq p_1=8/9$ and $q \geq q_1=1/9$, we obtain
\[
0< q < p <1.
\]

\textbf{Proof of Claim 2:}
Note that $[0, 1]^{S_y(I)}$ topologically embeds into $\pi^{-1}(y)$. Thus
\[
\Widim_\varepsilon(\pi^{-1}(y), d_I) \geq \dim ([0, 1]^{S_y(I)}) =|S_y(I)|.
\]
Consider the projection $p: \pi^{-1}(y) \to [0, 1]^{S_y(I+(-R, R))}$
sending $(y, v)$ to $v|_{S_y(I+(-R, R))}$. Then it is direct to verify that $p$ is an $(\varepsilon, d_I)$-embedding and hence
\[
\Widim_\varepsilon(\pi^{-1}(y), d_I) \leq \dim ([0, 1]^{S_y(I+(-R, R))}) \leq |S_y(I)|+2R.
\]

For any $r \in \NN$, by the construction of $Y$, $y$ admits a tiling in terms of $A_r$ and $B_r$. Removing these tiles inside $I$, the number $b$ of the remaining boundary pieces satisfies
$0 \leq b < 2\ell_r$.
Counting the digit $1$ in these tiles gives
\[
q_r(|I|-b) \leq |S_y(I)| \leq p_r(|I|-b)+b.
\]
It follows that $q_r|I| -2\ell_r \leq |S_y(I)| \leq p_r|I|+2\ell_r$ as desired.
\end{proof}


\begin{thebibliography}{99}

\bibitem[B16]{B16}
L.~Bowen. Zero entropy is generic. \emph{Entropy} \textbf{18} (2016), no.~6, Paper No.~220, 20 pp.

\bibitem[B17]{B17}
P.~Burton. Naive entropy of dynamical systems. \emph{Israel J. Math.} \textbf{219} (2017), no.~2, 637--659.

\bibitem[C15]{C15}
M.~Coornaert. \emph{Topological Dimension and Dynamical Systems}. Translated and revised from the 2005 French original. Universitext. Springer, Cham, 2015.

\bibitem[CV26]{CV26}
N.~Carrasco-Vargas. Averages of sub-additive functions through non-F\o lner sequences. \emph{arXiv:2611.08408}.

\bibitem[DFR16]{DFR16}
T.~Downarowicz, B.~Frej, and P.-P.~Romagnoli. Shearer's inequality and infimum rule for Shannon entropy and topological entropy. In \emph{Dynamics and Numbers}, 63--75, \emph{Contemp. Math.} \textbf{669}, Amer. Math. Soc., Providence, RI, 2016.

\bibitem[DHZ19]{DHZ19}
T.~Downarowicz, D.~Huczek, and G.~Zhang. Tilings of amenable groups. \emph{J. Reine Angew. Math.} \textbf{747} (2019), 277--298.

\bibitem[G99m]{G99m}
M.~Gromov. Topological invariants of dynamical systems and spaces of holomorphic maps. I. \emph{Math. Phys. Anal. Geom.} \textbf{2} (1999), no.~4, 323--415.

\bibitem[KLb]{KLb}
D.~Kerr and H.~Li. \emph{Ergodic Theory: Independence and Dichotomies}. Springer Monographs in Mathematics. Springer, Cham, 2016.

\bibitem[L12]{L12}
H.~Li. Compact group automorphisms, addition formulas and Fuglede--Kadison determinants. \emph{Ann. of Math. (2)} \textbf{176} (2012), no.~1, 303--347.


\bibitem[L26]{L26}
B.~Liang. Conditional sofic mean dimension. \emph{J. Differential Equations} \textbf{452} (2026), Paper No.~113785, 36 pp.

\bibitem[LY26]{LY26}
B.~Liang and K.~Yan. Naive mean dimension. \emph{Discrete Contin. Dyn. Syst. Ser. S} \textbf{25} (2026), 94--114.

\bibitem[Lin01]{Lin01}
E.~Lindenstrauss. Pointwise theorems for amenable groups. \emph{Invent. Math.} \textbf{146} (2001), 259--295.

\bibitem[LW00]{LW00}
E.~Lindenstrauss and B.~Weiss. Mean topological dimension. \emph{Israel J. Math.} \textbf{115} (2000), 1--24.

\bibitem[LQ25]{LQ25}
K.~Liu and Y.~Qiao. Relative topological entropy and relative mean dimension of induced factors. \emph{arXiv:2511.18040}.

\bibitem[HOST]{HOST}
Q.~Huo, K.~Ouyang, R.~Shi, and M.~Tsukamoto. Waist inequality and a Hurewicz-type theorem for mean dimension. \emph{arXiv:2611.22390}.

\bibitem[OW87]{OW87}
D.~S.~Ornstein and B.~Weiss. Entropy and isomorphism theorems for actions of amenable groups. \emph{J. Analyse Math.} \textbf{48} (1987), 1--141.

\bibitem[T25]{T25}
M.~Tsukamoto. On an analogue of the Hurewicz theorem for mean dimension. \emph{Israel J. Math.} \textbf{269} (2025), no.~1, 241--268.

\end{thebibliography}
\end{document}